\documentclass{ifacconf}

\usepackage{graphicx}      % include this line if your document contains figures
\usepackage{amsmath}
\usepackage{amssymb}
\usepackage{natbib}        % required for bibliography
\usepackage{comment}
\usepackage{array}
\usepackage{url}
\makeatletter
\let\IFACOriginalSsect\@ssect
\makeatother
\usepackage[bookmarks=false,hidelinks]{hyperref}
\makeatletter
\AtBeginDocument{\let\@ssect\IFACOriginalSsect}
\makeatother
\begin{document}
\begin{frontmatter}

%\title{Communication-Free Predictive Safety Filtering for Learning-Based Nonlinear Multi-Agent Systems under Limited Sensing} 
\title{Predictive Safety Filtering for Communication-Free Learning-Based Nonlinear Multi-Agent Systems}

\author[First]{Max Studt} 
\author[First]{Georg Schildbach} 

\address[First]{Institute for Electrical Engineering in Medicine, Luebeck, Germany (e-mail: \{m.studt, georg.schildbach\}@uni-luebeck.de).}

\begin{abstract}                % Abstract of 50--100 words
This paper presents a communication-free predictive safety filter for reinforcement-learning-based control of nonlinear multi-agent systems under limited sensing. Each agent independently certifies or modifies its policy-proposed input by computing a feasible contingency trajectory through a local predictive optimization problem. Provided that all agents adhere to a common safe-set update and contingency execution rule, the resulting scheme guarantees recursive feasibility and collision avoidance independently of policy quality. No inter-agent exchange of control inputs, reference states, or predicted trajectories is required.
\end{abstract}


\end{frontmatter}
%===============================================================================

\section{Introduction}
Reinforcement learning (RL) offers a flexible approach to synthesizing
control policies for autonomous agents operating in shared environments.
However, optimizing an expected cumulative reward does not, by itself,
ensure satisfaction of hard safety constraints during exploration or
deployment. Safety filters address this limitation by separating
performance-oriented decision making from safety certification.
A proposed input is accepted if its safe execution can be certified
and modified otherwise. Predictive safety filters implement this principle through model-based
finite-horizon optimization, accommodating nonlinear dynamics and
explicit state and input constraints
\citep{wabersich2021predictive}. \\
In multi-agent systems, safety certification is complicated by the
coupling between independently selected control inputs. An action
that appears safe for one agent may become unsafe when other agents
simultaneously change their behavior. Safety in multi-agent RL can be enforced through centralized
or factored shielding of joint actions
\citep{elsayedaly2021safe}, as well as through predictive
backup-policy rollouts evaluated at the joint-system level
\citep{zhang2019mamps}. However, centralized safety certification
requires timely access to joint state and action information,
while the increasing dimension of the joint system can impose a
substantial computational burden. These requirements can limit
scalability and complicate deployment in large robot teams,
particularly when communication bandwidth and reliability are
constrained. \\
Decentralized predictive filtering does not necessarily eliminate
communication requirements. Collision-avoidance constraints in
filtered RL can depend on horizon-dependent neighboring-agent
information, with safety and performance affected by restrictions
on communication range \citep{vinod2025decentralized}. \\
Without inter-agent communication, neighboring agents' future
inputs, reference states, and planned trajectories cannot generally
be assumed available. Collision avoidance must therefore rely on
locally observable information and compatible rules governing
agent behavior. Communication-free safety can be achieved through
reciprocal velocity-based collision avoidance
\citep{vandenberg2011reciprocal} or decentralized shielding under
general partial observability \citep{melcer2024shield}. However,
neither approach relies on online receding-horizon optimization
of a state-input trajectory subject to explicit nonlinear system
dynamics. \\
Another class of communication-free safety mechanisms is provided
by decentralized barrier-based filters, which modify nominal
inputs through local safety constraints
\citep{wang2017safety}. However, decentralizing these constraints
does not by itself guarantee their continued joint feasibility.
In crowded configurations, simultaneous barrier constraints can
become incompatible, rendering the local optimization problem
infeasible \citep{wang2017safety}. \\
Moreover, predictive adaptation can improve the behavior of
non-communicating RL agents under limited sensing, but assumes
an available decentralized safety shield whose general
construction is outside its scope
\citep{elyamani2026decentralized}. This leaves the complementary
design challenge of constructing an MPC-based safety filter
for nonlinear multi-agent systems that operates solely on
locally sensed current states and preserves both collision
avoidance and recursive feasibility without online inter-agent
communication.  \\
A common rule set enables communication-free contingency control
with collision-avoidance and recursive-feasibility guarantees
based on current state measurements
\citep{schildbach2026contingency}. Safe-set constructions extend
this principle to nonlinear multi-agent systems, including
limited-sensing settings
\citep{studt2026decentralized,studt2026limited}. In these contingency-MPC formulations, task performance is obtained
by optimizing a nominal trajectory alongside a contingency
trajectory. This requires an explicit nominal performance objective
and introduces a separate prediction sequence into the online
optimization. Choosing suitable performance costs can be demanding
in crowded environments, where progress toward a task reference
must be balanced against yielding, detours, and interactions with
other agents. A learned policy offers an alternative source of
nominal control decisions. Rather than optimizing a separate
nominal trajectory, the safety filter can seek an input close to
the policy proposal while retaining a feasible contingency
certificate. This replaces the online nominal planning component
without assigning the safety responsibility to the learned policy. \\
This paper develops a predictive safety filter that certifies
or modifies locally proposed RL inputs through receding-horizon
contingency optimization. Agent interaction relies on locally
sensed current states and a common safe-set update and contingency
execution rule. This rule set constitutes an offline design
agreement rather than an online communication protocol. \\
To the best of our knowledge, this is the first MPC-based
predictive safety filter for learning-based control of nonlinear
multi-agent systems that jointly guarantees recursive feasibility
and collision avoidance under limited local sensing without
online inter-agent communication, provided that all agents
adhere to a prescribed common rule set.

The main contributions are:
\begin{itemize}
    \item A communication-free predictive safety-filter formulation
    for nonlinear multi-agent systems that certifies or modifies
    RL input proposals through local receding-horizon contingency
    optimization, without optimizing a separate nominal trajectory.

    \item The integration of established safe-set update rules
    into predictive input certification under limited sensing,
    requiring only locally measured current neighbor states
    rather than exchanged inputs, references, or future plans.

    \item A recursive-feasibility and collision-avoidance analysis
    under the stated modeling, sensing, initialization, and
    common-rule-set assumptions, independently of the quality
    of the learned policy.

    \item A multi-robot warehouse navigation study with nonlinear
    unicycle dynamics, comparing filtered and unfiltered RL under
    the same reward formulation and scenario distribution.
\end{itemize}

\section{Problem Statement}
\label{sec:problem_statement}

\subsubsection{Notation:}
The sets of real numbers, nonnegative real numbers, and
nonnegative integers are denoted by $\mathbb{R}$,
$\mathbb{R}_{\geq 0}$, and $\mathbb{Z}_{\geq 0}$, respectively.
For integers $a \leq b$, define
$\mathbb{Z}_{a}^{b}:=\{a,a+1,\ldots,b\}$.
The Euclidean norm is denoted by $\|\cdot\|$, and
$\|z\|_{W}^{2}:=z^\top Wz$ for a positive definite matrix $W$.
For $c\in\mathbb{R}^{n_p}$ and $r\geq 0$, the closed Euclidean
ball is
\(
    \mathbb{B}(c,r)
    :=\{p\in\mathbb{R}^{n_p}:\|p-c\|\leq r\}.
\)
The agent index set is $\mathcal{I}:=\{1,\ldots,M\}$.
Discrete time is indexed by $t\in\mathbb{Z}_{\geq 0}$.
The next and previous sampling instants are denoted by
$t^{+}:=t+1$ and $t^{-}:=t-1$, respectively, with
$t^{-}$ used only for $t\geq 1$.
The prediction index $(k\mid t)$ denotes a quantity predicted
for time $t+k$ using information available at time $t$.
The superscripts $\mathrm{L}$ and $\mathrm{c}$ distinguish
learning-based input proposals and contingency predictions,
respectively. An asterisk denotes an optimal solution.
\subsection{Agent Dynamics and Safety Requirements}

Consider a system of $M$ agents indexed by
$i\in\mathcal{I}$. Each agent is described by the
discrete-time nonlinear dynamics
\begin{equation}
    x_i(t^+)=f_i(x_i(t),u_i(t)),
    \label{eq:agent_dynamics}
\end{equation}
where $x_i(t)\in\mathbb{R}^{n_i}$ and
$u_i(t)\in\mathbb{R}^{m_i}$ denote its state and
applied control input, respectively. The dynamics depend
only on the agent's own state and input; interactions
between agents arise through collision-avoidance
requirements. Admissible states and inputs satisfy
\begin{equation}
    x_i(t)\in\mathcal{X}_i,
    \qquad
    u_i(t)\in\mathcal{U}_i.
    \label{eq:state_input_constraints}
\end{equation}

The position of agent $i$ is
$p_i(t)=C_i x_i(t)\in\mathbb{R}^{n_p}$, where $C_i$
extracts the position components. Its occupied region
is modeled as
\begin{equation}
    \mathcal{B}_i(t)
    :=\mathbb{B}(p_i(t),r_i),
\end{equation}
with body radius $r_i>0$. Let
$\mathcal{W}_{\mathrm{free}}\subseteq\mathbb{R}^{n_p}$
denote the workspace excluding static obstacles.
Collision-free operation requires
\begin{align}
    \mathcal{B}_i(t)
    &\subseteq\mathcal{W}_{\mathrm{free}},
    && i\in\mathcal{I}, \label{eq:static_safety}\\
    \mathcal{B}_i(t)\cap\mathcal{B}_j(t)
    &=\emptyset,
    && i,j\in\mathcal{I},\ i\neq j.
    \label{eq:interagent_safety}
\end{align}
For the closed-ball body model, the latter condition
is equivalent to
$\|p_i(t)-p_j(t)\|>r_i+r_j$.

\subsection{Local Information and Learning-Based Inputs}

Each agent has access to its own state and measurements of
neighboring agents within a finite sensing radius
$R_{\mathrm{s}}>0$. Its sensing neighborhood is defined as
\begin{equation}
    \mathcal{N}_i(t)
    :=
    \left\{
        j\in\mathcal{I}\setminus\{i\}:
        \|p_j(t)-p_i(t)\|\leq R_{\mathrm{s}}
    \right\}.
    \label{eq:sensing_neighborhood}
\end{equation}
At each sampling instant, agent $i$ measures $x_i(t)$ and
$x_j(t)$ for all $j\in\mathcal{N}_i(t)$. No online
inter-agent communication is available. In particular,
neighboring agents' control inputs, task references, and
predicted trajectories are not exchanged. \\
A learning-based policy provides a proposed control input
\begin{equation}
    u_i^{\mathrm{L}}(t)
    =
    \pi_{\theta_i}\bigl(o_i(t)\bigr),
    \label{eq:learning_input}
\end{equation}
where $o_i(t)\in\mathcal{O}_i$ denotes the locally available
policy observation and $\theta_i$ its parameters.
The observation may contain the agent's state, its task
reference, available map information, and measurements
of neighboring agents and static obstacles within
the sensing radius $R_{\mathrm{s}}$. The policy observation
need not contain all information available to the safety
filter. In particular, limiting the number of neighbors
represented in $o_i(t)$ does not restrict the set
$\mathcal{N}_i(t)$ considered for safety certification. \\
The policy is not assumed to satisfy the safety requirements
\eqref{eq:static_safety}--\eqref{eq:interagent_safety}.
Instead, its proposed input is processed by a local
predictive safety filter before application to the system.
The filter seeks to retain the proposal whenever it admits
a feasible safety certificate and modifies it otherwise.
Its safety guarantees must hold independently of the policy
parameters and the proposed inputs.

\begin{assum}[Exact dynamics and measurements]
\label{ass:exact_model}
The evolution of each agent is exactly described by
\eqref{eq:agent_dynamics}. Its own state and the current
states of all agents in $\mathcal{N}_i(t)$ are measured
without error. Model mismatch, measurement noise,
and external disturbances are not considered.
\end{assum}

\begin{assum}[Common rule set]
\label{ass:common_rules}
All agents operate at common sampling instants and
adhere to a common safety-related rule set agreed
upon offline. Its implementation uses locally
available information and does not require online
inter-agent communication. 
\end{assum}

The common rule set does not require identical learning
policies, task references, or performance objectives.

\subsection{Safety-Filtering Objective}

The objective is to construct a local predictive safety
filter that maps the proposed input $u_i^{\mathrm{L}}(t)$
to an applied input $u_i(t)$. Starting from an admissible
initial configuration, the resulting closed loop must
satisfy \eqref{eq:state_input_constraints} and the safety
requirements
\eqref{eq:static_safety}--\eqref{eq:interagent_safety}
at all subsequent sampling instants, independently of
the proposed learning-based inputs. \\
For a positive definite weighting matrix
$W_i\in\mathbb{R}^{m_i\times m_i}$, intervention is measured by
\begin{equation}
    \left\|u_i(t)-u_i^{\mathrm{L}}(t)\right\|_{W_i}^{2}.
    \label{eq:filter_intervention}
\end{equation}
The filter seeks to minimize this deviation while
certifying the existence of an admissible future
continuation. A proposal is retained whenever such
a continuation can be certified. \\
Beyond the current input, the filter must ensure
recursive feasibility: feasibility at one sampling
instant must imply feasibility at the next under
the implemented control law. The initialization conditions
and the requirements on local sensing needed to
establish these properties are specified with the
filter construction. \\
Task completion and convergence to a reference are
not imposed as safety requirements; performance
remains the responsibility of the learning-based
policy.

\section{Communication-Free Predictive Safety Filter}
\label{sec:safety_filter}

\subsection{Generated and Active Safe Sets}
\label{sec:safe_sets}

The safety certificate is constructed using local regions
in position space. Following the safe-set formulation
in \citep{studt2026limited}, distinguish between a
state-dependent generated set and an active set used
to constrain the contingency trajectory. \\
For each agent $i$, let $\Gamma_i$ denote a deterministic
set-valued map defining
\begin{equation}
    \mathcal{G}_i(t)
    :=
    \Gamma_i\bigl(x_i(t)\bigr)
    \subseteq\mathbb{R}^{n_p}.
    \label{eq:generated_safe_set}
\end{equation}
The generated set provides a region for a feasible
fallback maneuver to a safe equilibrium. The conditions
on this maneuver are specified below.

\begin{assum}[Locally reconstructable generated sets] 
\leavevmode\\
The maps $\Gamma_j$ and their required parameters are
known to all agents. Thus, agent $i$ can reconstruct
$\mathcal{G}_j(t)$ from the measured state $x_j(t)$
for every $j\in\mathcal{N}_i(t)$.
\label{ass:known_generators}
\end{assum}

The active safe set $\mathcal{S}_i(t)$ additionally
accounts for interactions with neighboring agents and
satisfies
\begin{equation}
    \mathcal{S}_i(t)\subseteq\mathcal{G}_i(t).
    \label{eq:active_set_containment}
\end{equation}
Consequently, neighboring agents can reconstruct an
outer representation of $\mathcal{S}_i(t)$ without
knowing its exact geometry. Pairwise disjoint active
sets provide geometric separation, provided that
each agent's body remains inside its own active set.

\subsection{Contingency Certificate}
\label{sec:contingency_certificate}

For a prediction horizon $N_{\mathrm{c}}\in\mathbb{Z}_{>0}$,
the contingency plan of agent $i$ consists of
\begin{align}
    X_i^{\mathrm{c}}(t)
    :=\bigl(x_{i,(k\mid t)}^{\mathrm{c}}\bigr)_{k=0}^{N_{\mathrm{c}}}, \quad
    U_i^{\mathrm{c}}(t)
    :=\bigl(u_{i,(k\mid t)}^{\mathrm{c}}\bigr)_{k=0}^{N_{\mathrm{c}}-1}.
\end{align}
It is initialized at the measured state and follows
the agent dynamics:
\begin{align}
    x_{i,(0\mid t)}^{\mathrm{c}}
    &=x_i(t), \label{eq:contingency_initial}\\
    x_{i,(k+1\mid t)}^{\mathrm{c}}
    &=f_i\bigl(x_{i,(k\mid t)}^{\mathrm{c}},
              u_{i,(k\mid t)}^{\mathrm{c}}\bigr),
    \quad k\in\mathbb{Z}_{0}^{N_{\mathrm{c}}-1}.
    \label{eq:contingency_dynamics}
\end{align}
The predicted states and inputs satisfy
\begin{align}
    x_{i,(k\mid t)}^{\mathrm{c}}\in\mathcal{X}_i,
    k\in\mathbb{Z}_{0}^{N_{\mathrm{c}}}, \quad
    u_{i,(k\mid t)}^{\mathrm{c}}\in\mathcal{U}_i,
    k\in\mathbb{Z}_{0}^{N_{\mathrm{c}}-1}.
\end{align}
With $p_{i,(k\mid t)}^{\mathrm{c}}
:=C_i x_{i,(k\mid t)}^{\mathrm{c}}$, the predicted
body must remain inside the active safe set and
the obstacle-free workspace:
\begin{equation}
    \mathbb{B}\bigl(p_{i,(k\mid t)}^{\mathrm{c}},r_i\bigr)
    \subseteq
    \mathcal{S}_i(t)\cap\mathcal{W}_{\mathrm{free}},
    \quad k\in\mathbb{Z}_{0}^{N_{\mathrm{c}}}.
    \label{eq:contingency_body}
\end{equation}
The plan terminates at an admissible equilibrium \\
$(\bar{x}_i^{\mathrm{c}}(t),\bar{u}_i^{\mathrm{c}}(t))
\in\mathcal{X}_i\times\mathcal{U}_i$ satisfying
\begin{align}
    x_{i,(N_{\mathrm{c}}\mid t)}^{\mathrm{c}}
    =\bar{x}_i^{\mathrm{c}}(t), \quad
    \bar{x}_i^{\mathrm{c}}(t)
    =f_i\bigl(\bar{x}_i^{\mathrm{c}}(t),
               \bar{u}_i^{\mathrm{c}}(t)\bigr).
    \label{eq:contingency_equilibrium}
\end{align}
Thus, the terminal state can be maintained indefinitely by applying
$\bar{u}_i^{\mathrm{c}}(t)$.

Following \citep{studt2026limited}, the remaining
predicted body positions must also lie inside the
set generated at each predicted state:
\begin{equation}
    \mathbb{B}\bigl(p_{i,(\ell\mid t)}^{\mathrm{c}},r_i\bigr)
    \subseteq
    \Gamma_i\bigl(x_{i,(k\mid t)}^{\mathrm{c}}\bigr),
    \quad
    k\in\mathbb{Z}_{0}^{N_{\mathrm{c}}},
    \ell\in\mathbb{Z}_{k}^{N_{\mathrm{c}}}.
    \label{eq:tail_containment}
\end{equation}
This tail-containment condition ensures that the
remaining contingency maneuver is contained in
the region generated at the next predicted state.
Together with compatible updates of the active
safe sets, it provides the basis for retaining
a feasible shifted plan.

\subsection{Safe-Set Update under Limited Sensing}
\label{sec:safe_set_update}

The active safe sets are updated using the construction
in \citep{studt2026limited}. Each agent reconstructs the
generated sets of its currently sensed neighbors and
maintains local separating or bootstrap restrictions.

\subsubsection{Pairwise separating half-spaces.}
Suppose that $\mathcal{G}_i(t)$ and $\mathcal{G}_j(t)$
are disjoint compact convex sets. Let $n_{ij}(t)$
be a separating unit direction, oriented from
$\mathcal{G}_i(t)$ toward $\mathcal{G}_j(t)$, and define
\begin{align}
    a_{ij}(t)
    &:=\max_{p\in\mathcal{G}_i(t)}
        n_{ij}(t)^\top p,\\
    d_{ij}(t)
    &:=\min_{p\in\mathcal{G}_j(t)}
        n_{ij}(t)^\top p.
\end{align}
The separating boundary and corresponding half-space are
\begin{align}
    b_{ij}(t)
    &:=\frac{a_{ij}(t)+d_{ij}(t)}{2},\\
    \mathcal{H}_{ij}^{\mathrm{new}}(t)
    &:=\left\{
        p\in\mathbb{R}^{n_p}:
        n_{ij}(t)^\top p<b_{ij}(t)
    \right\}. \label{eq:InitialSeperator}
\end{align}
Both agents use a common deterministic construction
such that their half-spaces lie on opposite sides
of the same separating boundary. \\
Whenever the generated sets are disjoint, the stored
separator is updated. Otherwise, the previous separator
is retained:
\begin{equation}
    \mathcal{H}_{ij}(t)=
    \begin{cases}
        \mathcal{H}_{ij}^{\mathrm{new}}(t),
        &\mathcal{G}_i(t)\cap\mathcal{G}_j(t)=\emptyset,\\
        \mathcal{H}_{ij}(t^-),
        &\text{otherwise},
    \end{cases}
    \label{eq:separator_update}
\end{equation}
provided that a valid previous separator exists.

\subsubsection{Finite sensing and newly detected neighbors.}
Assume that the generated sets satisfy
\begin{equation}
    \mathcal{G}_i(t)
    \subseteq\mathbb{B}\bigl(p_i(t),R_{\max}\bigr)
    \quad \forall i,t,
    \label{eq:generated_set_bound}
\end{equation}
for a known finite bound $R_{\max}>0$.
The sensing condition
\begin{equation}
    R_{\mathrm{s}}\geq 2R_{\max}
    \label{eq:sensing_condition}
\end{equation}
ensures that agents outside each other's sensing
range have disjoint generated sets. \\
A neighbor may first be detected at $t$ when its
generated set already overlaps $\mathcal{G}_i(t)$.
If no separator is available, the previously generated
sets provide bootstrap restrictions:
\begin{equation}
    \mathcal{B}_{ij}:=\mathcal{G}_i(t^-),
    \qquad
    \mathcal{B}_{ji}:=\mathcal{G}_j(t^-).
    \label{eq:bootstrap_restrictions}
\end{equation}
These sets were disjoint before detection by
\eqref{eq:sensing_condition}. Each agent stores only
its own bootstrap restriction. The restrictions
are retained until the generated sets become
disjoint and a regular separator can be initialized.

\subsubsection{Active safe sets.}
Define the overlapping sensed neighbors
\begin{equation}
    \mathcal{N}_i^{\mathrm{ov}}(t)
    :=
    \left\{
        j\in\mathcal{N}_i(t):
        \mathcal{G}_i(t)\cap\mathcal{G}_j(t)
        \neq\emptyset
    \right\}.
\end{equation}
Partition this set into
$\mathcal{N}_i^{\mathrm{sep}}(t)$, containing neighbors
with valid stored separators, and
$\mathcal{N}_i^{\mathrm{boot}}(t)$, containing neighbors
with active bootstrap restrictions. Then
\begin{equation}
        \mathcal{S}_i(t)
        :=\;\mathcal{G}_i(t)
        \cap
        \bigcap_{j\in\mathcal{N}_i^{\mathrm{sep}}(t)}
        \mathcal{H}_{ij}(t)
        \cap
        \bigcap_{j\in\mathcal{N}_i^{\mathrm{boot}}(t)}
        \mathcal{B}_{ij}.
    \label{eq:active_safe_set_update}
\end{equation}
Separators need not constrain currently disjoint generated sets, but are stored
for possible subsequent overlap.

\subsection{Local Safety-Filter Optimization}
\label{sec:filter_optimization}

Let $\mathcal{F}_i(t)$ denote the set of contingency
certificates
\[
    \zeta_i(t)
    :=
    \bigl(
        X_i^{\mathrm{c}}(t),
        U_i^{\mathrm{c}}(t),
        \bar{x}_i^{\mathrm{c}}(t),
        \bar{u}_i^{\mathrm{c}}(t)
    \bigr)
\]
satisfying the initial condition
\eqref{eq:contingency_initial}, the dynamics
\eqref{eq:contingency_dynamics}, the predicted state
and input constraints, the body-containment condition
\eqref{eq:contingency_body}, the terminal equilibrium
conditions, and the tail-containment requirement
\eqref{eq:tail_containment}.
The active safe set entering these constraints is
given by \eqref{eq:active_safe_set_update}. \\
For the proposed input $u_i^{\mathrm{L}}(t)$,
agent $i$ solves
\begin{equation}
    \begin{aligned}
        \underset{\zeta_i(t)}{\operatorname{minimize}}
        \quad&
        \left\|
            u_{i,(0\mid t)}^{\mathrm{c}}
            -u_i^{\mathrm{L}}(t)
        \right\|_{W_i}^{2}\\
        \operatorname{subject\ to}\quad&
        \zeta_i(t)\in\mathcal{F}_i(t).
    \end{aligned}
    \label{eq:safety_filter_ocp}
\end{equation}
The applied input is the first input of the
resulting contingency plan:
\begin{equation}
    u_i(t)
    =
    u_{i,(0\mid t)}^{\mathrm{c},*}.
    \label{eq:filtered_input}
\end{equation}

The learning-based proposal appears only in the
objective of \eqref{eq:safety_filter_ocp}; it does
not affect the feasible set $\mathcal{F}_i(t)$.
Consequently, changing the policy or its proposed
input cannot by itself render a feasible filter
problem infeasible. Moreover, whenever a feasible
certificate exists with
$u_{i,(0\mid t)}^{\mathrm{c}}=u_i^{\mathrm{L}}(t)$,
the optimal objective value is zero and the
proposal is retained. \\
Only a contingency trajectory is optimized.
The terminal equilibrium is selected
subject to admissibility rather than proximity
to the task reference. This leaves performance-oriented
decisions to the learning-based policy while the
filter certifies their compatibility with
safety requirements.

\begin{rem}[Convergence]
A Lyapunov-type decrease constraint on the contingency
cost can additionally be added to~\eqref{eq:safety_filter_ocp}. It enforces convergence to the selected
terminal equilibrium if this equilibrium becomes
time-invariant
\citep{studt2026decentralized,studt2026limited,Saccani}.
Such an extension does not imply convergence to the
task reference and is not required for the safety
and recursive-feasibility guarantees established here.
\end{rem}

\subsection{Receding-Horizon Execution and Fallback}
\label{sec:filter_execution}

At each sampling instant, all agents update their
active safe sets, evaluate their local policies,
and solve \eqref{eq:safety_filter_ocp} independently.
The certified first inputs are applied simultaneously,
and the remaining contingency plans are retained.
After applying the first input of a feasible plan
computed at $t$, a candidate input sequence for
$t^{+}$ is obtained by shifting the remaining
inputs and appending the terminal equilibrium input:
\begin{equation}
    \widetilde{U}_i^{\mathrm{c}}(t^{+})
    :=
    \left(
        u_{i,(1\mid t)}^{\mathrm{c},*},
        \ldots,
        u_{i,(N_{\mathrm{c}}-1\mid t)}^{\mathrm{c},*},
        \bar{u}_i^{\mathrm{c},*}(t)
    \right).
    \label{eq:shifted_contingency}
\end{equation}
The corresponding state sequence is
\begin{equation}
    \widetilde{X}_i^{\mathrm{c}}(t^{+})
    :=
    \left(
        x_{i,(1\mid t)}^{\mathrm{c},*},
        \ldots,
        x_{i,(N_{\mathrm{c}}\mid t)}^{\mathrm{c},*},
        \bar{x}_i^{\mathrm{c},*}(t)
    \right).
    \label{eq:shifted_states}
\end{equation}
For $N_{\mathrm{c}}=1$, the shifted input sequence
consists only of the terminal equilibrium input. \\
Under exact dynamics, the shifted state sequence
starts at the measured successor state. The
terminal equilibrium permits continuation beyond
the original horizon. Preservation of the remaining
constraints under the safe-set update is established
in the subsequent analysis. \\
If no newly certified solution is available, the
retained feasible candidate is used instead.
Global optimality is therefore relevant to minimal
intervention, but is not required for safety:
any feasible certificate may be accepted, provided
that its first input is applied and its remaining
plan is retained.

\section{System-Theoretic Analysis}
\label{sec:analysis}

This section establishes recursive feasibility and
collision avoidance for the filtered closed loop.
The analysis combines the geometric properties
of the safe-set update with the contingency
certificate and its shifted continuation.

\begin{assum}[Initial feasibility and separation]
\label{ass:initial_feasibility}
At $t=0$, $\mathcal{F}_i(0)\neq\emptyset$ for every
$i\in\mathcal{I}$. The generated sets are pairwise
disjoint, and the active sets are initialized as
$\mathcal{S}_i(0)=\mathcal{G}_i(0)$. Separators for
initially sensed pairs are initialized according
to \eqref{eq:InitialSeperator}.
\end{assum}

This provides a sufficient initialization condition;
it does not require the generated sets to remain
disjoint during subsequent operation.

\begin{lem}[Compatibility of the safe-set update]
\label{lem:set_compatibility}
Suppose that the generated sets are compact and
convex, satisfy \eqref{eq:generated_set_bound}, and
the sensing condition \eqref{eq:sensing_condition}
holds. Under Assumptions~\ref{ass:common_rules},
\ref{ass:known_generators}, and
\ref{ass:initial_feasibility}, the update
\eqref{eq:active_safe_set_update} satisfies
\begin{align}
    \mathcal{S}_i(t)&\subseteq\mathcal{G}_i(t),\\
    \mathcal{S}_i(t)\cap\mathcal{S}_j(t)&=\emptyset,
    \qquad i\neq j.
\end{align}
Moreover, every separating or bootstrap restriction
active at $t^{+}$ contains $\mathcal{S}_i(t)$.
\end{lem}

The geometric argument follows the safe-set
construction in \citep{studt2026limited}.
Existing restrictions are retained during overlap.
A newly activated separator contains the previously
generated set, while a new bootstrap restriction
equals that set. Pairwise separation follows
from disjoint generated sets, opposite separating
half-spaces, or disjoint bootstrap restrictions.

\begin{thm}[Recursive feasibility and safety]
\label{thm:recursive_safety}
Suppose \\ that Assumption~\ref{ass:exact_model}
and the conditions of
Lemma~\ref{lem:set_compatibility} hold.
If each agent applies the first input of a feasible
contingency certificate and retains its remaining
plan, then
\[
    \mathcal{F}_i(t)\neq\emptyset
    \quad
    \text{for all }i\in\mathcal{I},
    \quad t\in\mathbb{Z}_{\geq 0}.
\]
The resulting closed loop satisfies
\eqref{eq:state_input_constraints} and
\eqref{eq:static_safety}--\eqref{eq:interagent_safety}
at every sampling instant, independently of the
learning-based input proposals.
\end{thm}
For a contingency state sequence $X_i^{\mathrm{c}}$, define
\[
    \mathcal{T}_{i,k}(X_i^{\mathrm{c}})
    :=
    \bigcup_{\ell=k}^{N_{\mathrm{c}}}
    \mathbb{B}(C_i x_\ell,r_i).
\]
\begin{pf}
    Let $\zeta_i(t)\in\mathcal{F}_i(t)$ and construct the
shifted candidate $\widetilde{\zeta}_i(t^{+})$
according to
\eqref{eq:shifted_contingency}--\eqref{eq:shifted_states},
retaining the terminal equilibrium.
Exact dynamics imply
$x_i(t^{+})=x_{i,(1\mid t)}^{\mathrm{c}}$.
Thus, the initial condition, dynamics, state and
input constraints, static safety constraints,
and terminal equilibrium conditions are preserved. \\
Previous feasibility and tail containment at
prediction stage $1$ give
\begin{equation}
    \mathcal{T}_{i,0}
        \bigl(\widetilde{X}_i^{\mathrm{c}}(t^{+})\bigr)
    \subseteq
    \mathcal{S}_i(t)\cap\mathcal{G}_i(t^{+}).
    \label{eq:shifted_region_containment}
\end{equation}
Every separating or bootstrap restriction defining $\mathcal{S}_i(t^{+})$
contains $\mathcal{S}_i(t)$ by
Lemma~\ref{lem:set_compatibility}. Therefore,
\begin{equation}
    \mathcal{T}_{i,0}
        \bigl(\widetilde{X}_i^{\mathrm{c}}(t^{+})\bigr)
    \subseteq\mathcal{S}_i(t^{+}).
\end{equation}

For $k\in\mathbb{Z}_{0}^{N_{\mathrm{c}}-1}$,
repetition of the terminal state yields
\begin{align}
    \mathcal{T}_{i,k}
        \bigl(\widetilde{X}_i^{\mathrm{c}}(t^{+})\bigr)
    &=
    \mathcal{T}_{i,k+1}
        \bigl(X_i^{\mathrm{c}}(t)\bigr)
    \notag\\
    &\subseteq
    \Gamma_i\bigl(x_{i,(k+1\mid t)}^{\mathrm{c}}\bigr)
    \notag\\
    &=
    \Gamma_i\bigl(
        \widetilde{x}_{i,(k\mid t^{+})}^{\mathrm{c}}
    \bigr).
\end{align}
For $k=N_{\mathrm{c}}$, the same inclusion follows
from the previous terminal-stage tail-containment
condition. Hence all constraints are satisfied,
so $\widetilde{\zeta}_i(t^{+})\in\mathcal{F}_i(t^{+})$.
Induction establishes recursive feasibility. \\
Moreover,
\[
    \mathcal{B}_i(t)\subseteq
    \mathcal{S}_i(t)\cap\mathcal{W}_{\mathrm{free}},
    \qquad
    \mathcal{S}_i(t)\cap\mathcal{S}_j(t)=\emptyset,
\]
which implies static and inter-agent collision
avoidance. The proposal $u_i^{\mathrm{L}}(t)$
does not enter any feasibility condition.
\end{pf}

\section{Simulation Study}
Demonstration videos of the simulation study are available at
\url{https://youtu.be/mAz5TykhHM4}.
\label{sec:simulation}

\subsection{Warehouse Environment and Robot Model}

\begin{figure}[h]
    \centering
    \includegraphics[width=1\linewidth]{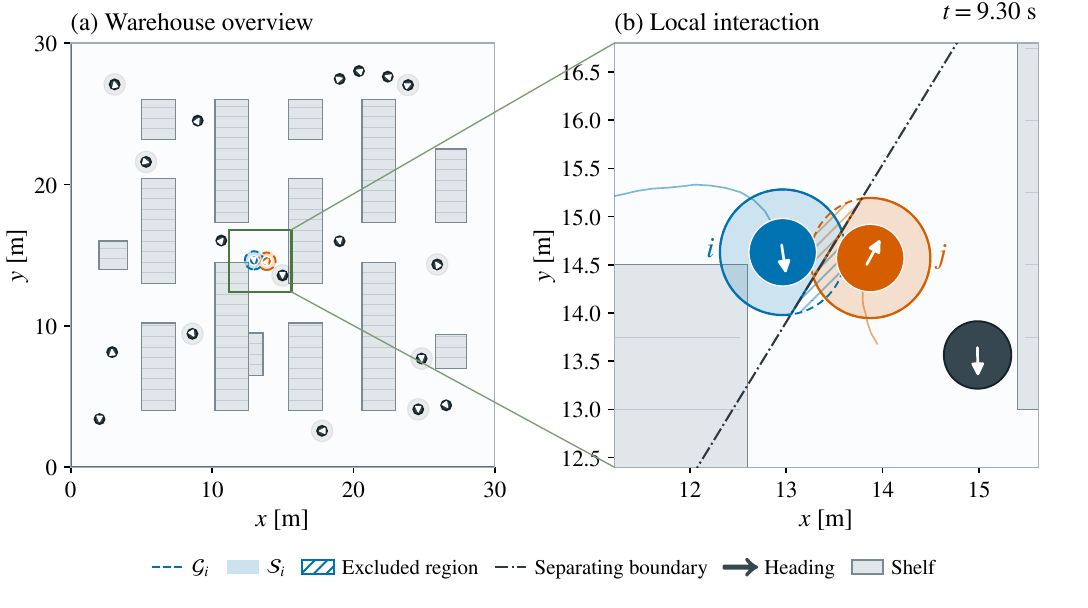}
    \caption{Warehouse scenario with a zoomed interaction illustrating
            the restriction of overlapping generated sets by a stored
            separating half-plane.}
\label{fig:warehouse-safe-set-zoom}
\end{figure}

The filter is evaluated in a $30\,\mathrm{m}\times30\,\mathrm{m}$
warehouse with fourteen rectangular shelves and 20--25 robots
with randomly sampled collision-free initial positions and
individual goals, see Fig.~\ref{fig:warehouse-safe-set-zoom}.
Safety certification uses only perfectly detected, unoccluded
neighbor states and obstacle geometry within
$R_{\mathrm{s}}$.
A static obstacle is detected whenever its occupied region
intersects the sensing ball. \\
Each robot follows a unicycle model with
longitudinal acceleration:
\begin{equation}
    \begin{aligned}
        \dot{p}_{x,i}&=v_i\cos\psi_i, &
        \dot{p}_{y,i}&=v_i\sin\psi_i,\\
        \dot{\psi}_i&=\omega_i, &
        \dot{v}_i&=a_i,
    \end{aligned}
    \label{eq:unicycle_model}
\end{equation}
where
$x_i=[p_{x,i},p_{y,i},\psi_i,v_i]^\top$
and $u_i=[a_i,\omega_i]^\top$.
Inputs are held constant over sampling intervals
of length $T_{\mathrm{s}}=0.15\,\mathrm{s}$.
The physical limits are
\begin{equation}
    \begin{aligned}
        0&\leq v_i\leq1.1\,\mathrm{m/s},\\
        -2.5\,\mathrm{m/s^2}
        &\leq a_i\leq1.5\,\mathrm{m/s^2},\\
        |\omega_i|&\leq1.8\,\mathrm{rad/s}.
    \end{aligned}
    \label{eq:robot_limits}
\end{equation}
Each robot has a of radius
$r_i=0.35\,\mathrm{m}$. Reverse motion is excluded,
but rotation in place is permitted. \\
Goal arrival requires a position error below $0.25\,\mathrm{m}$,
without a heading requirement.
Completed robots brake to rest and remain physical obstacles.
Episodes end upon arrival of all robots or after 300 intervals
($45\,\mathrm{s}$).
Both control approaches use identical scenario and task settings.

\subsection{Learning-Based Controller and Reward}
A shared Soft Actor-Critic policy
\citep{haarnoja2018soft} is trained in 20 parallel environments.
Actor and critic networks have two hidden layers of 128 units.
Training uses a learning rate of $3\times10^{-4}$,
discount factor $0.99$, batch size 256, and entropy
coefficient $0.05$. \\
The 93-dimensional observation comprises ego-state and goal
information, three motion-history features, 16 geometric
range measurements within $R_{\mathrm{s}}$, up to six nearest
detected robots with masked padding, and three robot-relative
route preview points at $0.7$, $1.5$, and $3\,\mathrm{m}$.
Following global-path guidance for local RL navigation
\citep{kastner2021connecting}, routes are pre-computed using
Dijkstra's algorithm \citep{dijkstra1959note} on the static
map, independently of other robots.
The safety filter considers all detected neighbors and obstacles,
irrespective of the policy's fixed observation size. \\
For each unfinished robot, the reward is
\begin{equation}
    \begin{split}
        \rho_i(t)
        =\;&2\bigl(D_i(t)-D_i(t^{+})\bigr)
        -0.5T_{\mathrm{s}}+50g_i(t)\\
        &-10c_i^{\mathrm{rob}}(t)
        -10c_i^{\mathrm{stat}}(t),
    \end{split}
    \label{eq:simulation_reward}
\end{equation}
where $D_i$ is the remaining static-map route distance along the according Djikstra path,
$g_i$ indicates first goal arrival, and
$c_i^{\mathrm{rob}}$ and $c_i^{\mathrm{stat}}$
indicate robot and static-obstacle collision per step. \\
Filtered and unfiltered policies are trained
separately under identical observation, reward,
and training settings. The latter applies proposed
inputs subject only to physical limits.
Collisions incur penalties but neither terminate
episodes nor trigger contact-response dynamics.
Filtered replay stores proposed actions and the
transitions resulting from their filtered execution. 

\subsection{Safety-Filter Implementation}
The contingency horizon is $N_{\mathrm{c}}=5$.
The generated set is
\begin{equation}
    \mathcal{G}_i(t)
    =
    \mathbb{B}\bigl(p_i(t),R_i(t)\bigr),
\end{equation}
whose radius accounts for the robot body, one
sampling interval of acceleration, and subsequent
braking:
\begin{align}
    v_i^{+}(t)
    &:=\min\{v_i(t)+a_{\max}T_{\mathrm{s}},v_{\max}\},\\
    R_i(t)
    &:=r_i
    +\frac{v_i(t)+v_i^{+}(t)}{2}T_{\mathrm{s}}
    +\frac{(v_i^{+}(t))^2}{2|a_{\min}|},
    \label{eq:simulation_safe_radius}
\end{align}
where $a_{\max}=1.5\,\mathrm{m/s^2}$ and
$a_{\min}=-2.5\,\mathrm{m/s^2}$.
The resulting maximum radius is
$R_{\max}=0.757\,\mathrm{m}$, satisfying
$2R_{\max}=2R(v_{\mathrm{max}}(t))<R_{\mathrm{s}}=3.5\,\mathrm{m}$. \\
Static obstacle avoidance in (15) is enforced through
hard constraints on the distance to locally detected
shelves and walls.  Since the predicted robot bodies remain inside
$\mathcal{G}_i(t)\subseteq
\mathbb{B}(p_i(t),R_{\max})$ and
$R_{\mathrm{s}}\geq 2R_{\max}$,
undetected obstacles cannot intersect a feasible
contingency trajectory. Local obstacle detection therefore
preserves the shifted-plan feasibility argument. \\
The weighting in \eqref{eq:safety_filter_ocp} is set to:
\begin{equation}
    W_i
    =
    \operatorname{diag}
    \left(|a_{\min}|^{-2},\omega_{\max}^{-2}\right).
\end{equation}
The nonlinear programs are implemented in CasADi
and solved using IPOPT \citep{wachter2006implementation}, with at most 100 iterations
and a solver CPU-time limit of 0.1 s.

\subsection{Results}
\begin{figure}[!htbp]
    \centering
    \includegraphics[width=\linewidth]{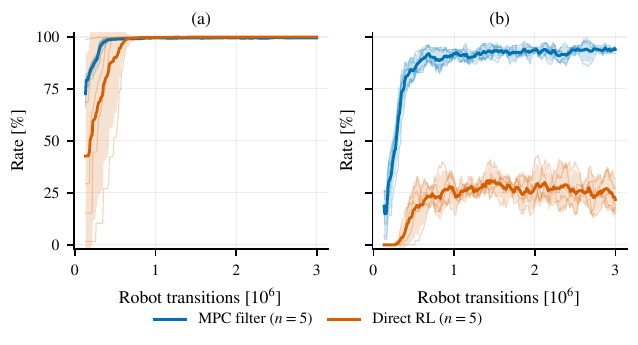}
    \caption{Training performance:
    (a) individual robot arrival;
    (b) fleet completion without any collision.
    Solid lines show means over five runs per approach,
    thin lines show individual runs, and shading indicates
    pointwise 95\% Student-$t$ confidence intervals.}
    \label{fig:learning_curves}
\end{figure}

Filtered and unfiltered RL are each trained using
five independent random seeds, with identical
environment settings and training budgets. Figure~\ref{fig:learning_curves} compares the
training runs per approach, each collecting three million
robot transitions. Both methods attain high individual arrival
rates, while filtering substantially improves
collision-free fleet completion.

For evaluation, the final policies are frozen and executed
deterministically on the same 100 previously unused
scenarios per policy.
Table~\ref{tab:evaluation} summarizes performance and
training cost across the five policies per approach.

\begin{table}[!htbp]
     \centering
    \caption{Evaluation of final policies. Entries report mean $\pm$ standard deviation
    across five training runs per approach.}
    \label{tab:evaluation}
    \small
    \setlength{\tabcolsep}{4pt}
    \begin{tabular}{@{}p{0.49\columnwidth}cc@{}}
        \hline
        \noalign{\vskip 3pt}
        Metric
        & \shortstack{MPC-filtered\\RL}
        & \shortstack{Unfiltered\\RL}\\
        \hline \noalign{\vskip 1pt}
        Individual robot arrival [\%]
        & $99.37 \pm 0.26$ & $99.94 \pm 0.05$\\ \hline \noalign{\vskip 3pt}
       \shortstack[l]{Collision-free \\individual robot arrival [\%]}
        & $99.37 \pm 0.26$ & $83.21 \pm 4.82$\\ \hline \noalign{\vskip 3pt}
        %Fleet completion [\%] 
        %& $89.20\pm3.35$ & $98.80\pm1.10$\\ \hline \noalign{\vskip 3pt}
        \shortstack[l]{Fleet completion \\ without any collision [\%]} 
        & $89.20\pm3.35$ & $12.20\pm7.60$\\ \hline \noalign{\vskip 1pt}
        Mean arrival time [s]
        & $11.32\pm0.05$ & $10.58\pm0.09$\\
        \hline
        Training wall-clock time [h]
        & $5.41 \pm 0.12$ & $1.72 \pm 0.01$ \\
        \hline
    \end{tabular}
\end{table}

No robot--robot or robot--obstacle collisions were recorded
with the filter during training or evaluation, consistent
with the safety guarantees under the stated assumptions.
Filtered RL achieves $99.37\%$ individual arrival and
$89.20\%$ collision-free fleet completion, compared with
$99.94\%$ and $12.20\%$ for unfiltered RL.
These metrics measure different outcomes: a single robot
failing to arrive within the time limit renders the entire
fleet unsuccessful. The filtered fleet-completion deficit
therefore reflects non-arrival, not collisions.
Safety and recursive feasibility do not guarantee goal
convergence or freedom from deadlocks. \\
Filtering increases mean arrival time from $10.58$ to
$11.32\,\mathrm{s}$ and training wall-clock time from
$1.72$ to $5.41\,\mathrm{h}$.
Arrival times include only completed tasks.
The filter thus preserves high individual task performance
while preventing collisions, at the cost of additional
computation.

\section{Conclusion}

To the best of the authors' knowledge, this paper presented
the first MPC-based predictive safety filter for learning-based
control of nonlinear multi-agent systems that jointly guarantees
collision avoidance and recursive feasibility under limited
sensing without online inter-agent communication.
A common safe-set update and contingency execution
rule preserves recursive feasibility and collision
avoidance independently of policy quality, without
exchanging neighboring agents' inputs or future plans.
The warehouse simulations indicate that the
filter enables effective navigation while preventing
collisions, at the cost of additional computation.
Task completion and deadlock avoidance remain outside
the theoretical guarantees. Future work will address
model uncertainty and imperfect sensing.

\bibliography{ifacconf}             % bib file to produce the bibliography
                                                                                   
\end{document}